\documentclass[11pt]{article}

\usepackage[paperwidth=8.5in,paperheight=11.0in,
  left=0.7in,right=1.0in,top=1.0in,bottom=1.3in,
  includefoot,heightrounded]{geometry}

\newcommand{\href}[1]{#1} 

\usepackage{datetime2}
\usepackage{textcomp}
\usepackage{lineno}
\usepackage{ifthen}
\usepackage{cite}
\usepackage{booktabs}
\newboolean{PrintVersion}
\usepackage{lipsum}
\usepackage{makecell}
\usepackage{multirow}  
\usepackage{tikz}
\usetikzlibrary{arrows.meta,positioning}

\usepackage{xcolor}
\usepackage{amsmath,amssymb,amstext}

\usepackage{centernot}
\usepackage{pgfplots}
\usepackage[pdftex,letterpaper=true,pdfpagelabels=true,pagebackref=true,bookmarks]{hyperref} 

\hypersetup{
    plainpages=false,       
    pdfpagelabels=true,     
    bookmarks=true,         
    unicode=false,          
    pdftoolbar=true,        
    pdfmenubar=true,        
    pdffitwindow=false,     
    pdfstartview={FitH},    
    pdftitle={Strict Feasibility and Sensitivity Analysis},    
    pdfnewwindow=true,      
    colorlinks=true,        
    linkcolor=blue,         
    citecolor=green,        
    filecolor=magenta,      
    urlcolor=cyan           
}
\ifthenelse{\boolean{PrintVersion}}{   
\hypersetup{	
    citecolor=black,%
    filecolor=black,%
    linkcolor=black,%
    urlcolor=black}
}{} 

\let\origdoublepage\cleardoublepage
\newcommand{\clearemptydoublepage}{%
\clearpage{\pagestyle{empty}\origdoublepage}}
\let\cleardoublepage\clearemptydoublepage

\usepackage{float}
\restylefloat{table}
\usepackage{bbm}
\usepackage{exscale}
\usepackage{tabularx}
\usepackage{syntonly}
\usepackage{lineno}

\usepackage{algorithm}
\usepackage{algorithmic}
\usepackage{amssymb}
\usepackage{amsmath}
\usepackage{amsthm}
\usepackage{latexsym}
\usepackage{makeidx}   
\usepackage{longtable}
\usepackage{comment}
\usepackage{caption}
\usepackage{subcaption}

\usepackage{enumerate}
\usepackage{longtable}
\usepackage{xfrac}
\usepackage{blkarray}

\usepackage{algorithmic}
\usepackage{setspace}  

\usepackage[noabbrev]{cleveref}
\makeindex

\let\oldindex\index
\renewcommand*{\index}[1]{\oldindex{#1}\ignorespaces}

\newtheorem{theorem}{Theorem}[section]

\newtheorem{definition}[theorem]{Definition}
\newtheorem{corollary}[theorem]{Corollary}
\newtheorem{example}[theorem]{Example}
\newtheorem{assump}[theorem]{Assumption}
\newtheorem{prop}[theorem]{Proposition}

\newtheorem{remark}[theorem]{Remark}

\crefname{thm}{Theorem}{Theorems}
\Crefname{thm}{Theorem}{Theorems}
\crefname{problem}{Problem}{Theorems}
\Crefname{problem}{Problem}{Theorems}
\crefname{conjecture}{Conjecture}{Theorems}
\Crefname{conjecture}{Conjecture}{Theorems}
\crefname{proposition}{Proposition}{Propositions}
\Crefname{proposition}{Proposition}{Propositions}
\crefname{prop}{Proposition}{Propositions}
\Crefname{prop}{Proposition}{Propositions}
\crefname{cor}{Corollary}{Corollaries}
\crefname{lem}{Lemma}{Lemmas}
\Crefname{lem}{Lemma}{Lemmas}
\theoremstyle{definition}
\crefname{assump}{Assumption}{assumptions}
\Crefname{assump}{Assumption}{Assumptions}
\crefname{problem}{Problem}{problems}
\Crefname{problem}{Problem}{Problems}
\crefname{definition}{Definition}{definitions}
\Crefname{definition}{Definition}{Definitions}
\crefname{defn}{Definition}{definitions}
\Crefname{defn}{Definition}{Definitions}
\crefname{remark}{Remark}{Remarks}
\Crefname{remark}{Remark}{Remarks}
\crefname{rmk}{Remark}{Remarks}
\Crefname{rmk}{Remark}{Remarks}
\crefname{example}{Example}{Examples}
\Crefname{example}{Example}{Examples}
\crefname{align}{}{}
\Crefname{align}{}{}
\crefname{equation}{}{}
\Crefname{equation}{}{}

\DeclareMathOperator{\Int}{{int}}

\newcommand{\LP}{\textbf{LP}\,}
\newcommand{\LPp}{\textbf{LP}}

\newcommand{\FR}{\textbf{FR}\,}
\newcommand{\FRp}{\textbf{FR}}

\newcommand{\MFCQ}{{\bf{\rm MFCQ\,}}}
\newcommand{\MFCQp}{{\bf{\rm MFCQ}}}

\def\R{\mathbb{R}}

\def\Rn{\mathbb{R}^n}
\def\Rm{\mathbb{R}^m}

\def\Rmn{\R^{m\times n}}

\def\Rnp{\mathbb{R}_+^n}
\def\Rmp{\mathbb{R}_+^m}

\newcommand{\cD}{{\mathcal D}}

\newcommand{\cI}{{\mathcal I}}
\newcommand{\cJ}{{\mathcal J}}

\newcommand{\cP}{{\mathcal P}}

\newcommand{\cX}{{\mathcal X}}
\newcommand{\cY}{{\mathcal Y}}

\newcommand{\bbm}{\begin{bmatrix}}
\newcommand{\ebm}{\end{bmatrix}}
\newcommand{\bem}{\begin{pmatrix}}
\newcommand{\eem}{\end{pmatrix}}
\newcommand{\nc}{\newcommand}

\nc{\ip}[2]{\left\langle #1, #2 \right\rangle}
\nc{\norm}[1]{\left\| #1 \right\|}
\nc{\what}{\widehat}
\nc{\horzbar}{\rotatebox[origin=c]{90}{$\vert$}}
\def\<{\langle}
\def\>{\rangle}

\newcommand{\textdef}[1]{\index{#1}\textit{#1}}

\usepackage{mathtools}  

\numberwithin{algorithm}{section}
\numberwithin{equation}{section}
\numberwithin{figure}{section}
\numberwithin{table}{section}

\DeclareMathOperator{\supp}{supp}

\DeclareMathOperator{\range}{range}

\usepackage{mathrsfs}

\begin{document}



	\title{
On Shadow Prices and Regularity in Linear Programming
}
	             \author{
 \href{}{Haesol Im}
	\and
	\href{http://www.math.uwaterloo.ca/~hwolkowi/}
	{Henry Wolkowicz}%
	\thanks{Department of Combinatorics and Optimization
	Faculty of Mathematics, University of Waterloo, Waterloo,
	Ontario, Canada N2L 3G1; Research supported by The Natural
	Sciences and Engineering Research Council of Canada;
	\url{www.math.uwaterloo.ca/\~hwolkowi}.
	}
	}

\maketitle

\begin{abstract}

A shadow price of a linear program provides a measure of marginal change
in the optimal value in response to a change in the available resource.
Compared to explicit market prices that can change quickly and 
dramatically for resources, shadow prices are
internal calculated values that indicate true economic values.
 They can be used to quantify the opportunity
cost of resources such as labour, steel or land, helping decision-makers
assess trade-offs in resource allocation. Essentially, if the shadow
price is greater than the market price, then it is worth paying,
and/or buying, more for that resource.

We explore the relationships between strict feasibility and shadow
prices in the standard symmetric form of linear programs.
We identify the underlying causes of two-sided shadow prices and 
demonstrate that the absence of strict feasibility is the primary factor
contributing to this phenomenon.
And we show how applying facial reduction and
identifying implicit equalities results in meaningful shadow prices.
\end{abstract}

	

\tableofcontents

\section{Introduction}

Shadow prices of a linear program, \LPp, provide a measure of the marginal
change in the optimal value in response to changes in the available resources.
In contrast to market prices that can change dramatically under the 
influence of many external factors, shadow prices are internally
calculated values that reflect the true economic values.
Applications of shadow prices are too numerous to cite, e.g.,~carbon pricing~\cite{WANG2022106038}, risk management \cite{MARIANI20191178}, etc.
Shadow prices quantify the opportunity cost of a unit of a resource, such as an hour of labour, a ton of steel, or a unit of land. 
They therefore help decision makers assess trade-offs when allocating resources. 
For example, 
if the shadow price of  the $i$-th resource is higher than the shadow price of the $j$-th resource, 
the decision maker should prioritize increasing the $i$-th resource
rather than the $j$-th resource.  And in particular, if the shadow price of a resource 
is greater than its market price, then it is worth paying more for that
resource.

Since shadow prices present the marginal change in the optimal value relative to changes in the problem data, 
they are closely tied to sensitivity analysis.
A fundamental concept that arises in this area is \LP degeneracy, which
is known to cause the optimal value function to be non-smooth with respect to the problem data. 
Recently, it is shown in~\cite{ImWolk:22} that the absence of strict
feasibility leads to total degeneracy, i.e.,~degeneracy of all basic
feasible solutions.\footnote{Though strict feasibility is generic
theoretically \cite{DurJaSt:12}, loss or absence of strict feasibility
often occurs in practical applications,
e.g., $70\%$ of problems in the \textsc{NETLIB} database
 are degenerate~\cite{ImWolk:22}. Moreover, absence of strict
feasibility is model dependent, i.e.,~one can rewrite the problem using
facial reduction, \FRp, and obtain regularity, e.g.,~\cite{DrusWolk:16}.}
While the relationships between degeneracy and shadow prices are well-established in the literature, e.g., see~\cite{MR536349}, 
the connection between the absence of strict feasibility and shadow
prices has received relatively little attention, though some work for the
convex case appears in e.g.,~\cite{w5,w10}.

In this paper, we explore the economic implications resulting from the absence of strict feasibility of an \LP given in symmetric form. In particular, we show the following.
\begin{enumerate}
\item The absence of strict feasibility---as manifested by implicit equalities---is an underlying cause of two-sided shadow prices. 

\item The absence of strict feasibility necessarily
results in \emph{at least \underline{one}} of the following outcomes: 
\begin{enumerate}
\item there is a constraint with the $0$-right shadow price (i.e., marginally increasing the right-hand side value does not impact the optimal value); 
\\or
\item there is an asset that generates no marginal profit when short-sold (i.e., relaxing its nonnegativity constraint does not increase profit).
\end{enumerate}
\end{enumerate}
To achieve this, we consider facial reduction, \FRp, for detecting constraints that are always binding (implicit equalities) and  interpret their implications for sensitivity analysis.

\subsection{Problem in Symmetric Form and Assumptions}

\index{linear program, \LPp}
\index{\LPp, linear program}

We focus on the primal maximization linear program, \LPp, in symmetric form
\begin{equation}
\label{eq:mainprob}
p^* = \max \{ c^T x: Ax \le b, x \ge 0\}, \qquad (\cP)
\end{equation}
where $c$, $b$ are real-valued vectors of $n$, $m$ elements, respectively, and $A$ is a real-valued $m$-by-$n$ matrix.
The symmetric form \eqref{eq:mainprob}  arises frequently in economic models concerning the best consumption of $n$ goods.
In this setting, the goal is to maximize the profit, find $p^*$, by finding an
optimal production strategy for the $n$ items represented by 
$x$, subject to the constraint that the available resources, represented by $b$, are used within their capacities.
Here, $A$, $b$ and $c$ represent the constraint coefficients, available resource capacities, and the per-unit profit, respectively.

\index{$\cX$, primal feasible region}
\index{primal feasible region, $\cX$}
\index{$\cX^*$, primal optimal set}
\index{primal optimal set, $\cX^*$}

For \eqref{eq:mainprob}, we let $\cX$ be the primal feasible region and 
$\cX^*$ be the set of primal optimal solutions.
We make the following assumptions on \cref{eq:mainprob}.
\begin{assump}
The optimal value $p^*$ is finite. (Thus $\cX\neq \emptyset$.)
\end{assump}
\begin{assump}
\label{assump:NoZeroRow}
The matrix $A$ does not contain any row or column consisting entirely of $0$'s. 
\end{assump}

The fundamental properties of \LP that we use below
appear in many excellent books,
e.g.,~\cite{murty1983linear,Vanderbei:98,MR717219,BT97}.

\subsection{Notation}
\label{sec:Notation}

\index{$\Rnp$, nonnegative orthant}
\index{nonnegative orthant, $\Rnp$}
\index{$\Rmn$, real vector space of $m$-by-$n$ matrices}
\index{real vector space of $m$-by-$n$ matrices, $\Rmn$}
\index{$A(:,\cI)$, submatrix of $A$ with columns in $\cI$}
\index{$\supp$}
\index{$x(\cI)$, subvector of $x$ with elements in the index set $\cI$}

We let $\Rn,\Rmn$ denote the standard real $n$-vector and matrix spaces,
respectively;
$\Rnp$  denotes the nonnegative orthant.
Given $A\in \Rmn$, we use the \textsc{MATLAB} notation for representing submatrices of $A$,
e.g.,~$A(:,\cI) \in \R^{m\times |\cI|}$ is the submatrix of columns.
Similarly, given a vector $x\in \Rn$ and an index set~$\cI\in \{1,\ldots, n\}$,  $x(\cI)\in \R^{|\cI|}$ is the subvector of $x$ formed by the elements in the index set~$\cI$.
We use $I_n$  to denote the $n$-by-$n$ identity matrix, and we omit the subscript if the dimension is clear. 
We let $e$ denote the all-ones vector, again of appropriate dimension;
and we let $\<\cdot, \cdot\>$ denote the standard inner product.
Given a vector $x$, its support is $\supp(x) = \{i: x_i \ne 0\}$.
Given a matrix $X$, we let $\range(X)$ be the space spanned by the columns of $X$.
\index{support, $\supp(x) = \{i: x_i \ne 0\}$}
\index{$\supp(x) = \{i: x_i \ne 0\}$, support}


\section{Shadow Prices and Absence of Strict Feasibility}

In this section we revisit well-known results on shadow prices involving
degeneracy and study properties of the primal constraints
and the feasible set $\cX$ when strict feasibility fails.

\subsection{Degeneracy and Two-Sided Shadow Prices}
\label{sec:DegenShadowPrelim}

\index{$\cY$, dual feasible set}
\index{dual feasible set, $\cY$}
\index{$\cY^*$, dual optimal set}
\index{dual optimal set, $\cY^*$}
\index{$(\cD)$, dual problem}
\index{dual problem, $(\cD)$}

Shadow prices arise from the dual of the primal problem~\eqref{eq:mainprob}. 
The dual of \eqref{eq:mainprob} is found from
\begin{equation}
\label{eq:dualProb}
\begin{array}{rcll}
p^*& =&\max\limits_{x\geq 0} \min\limits_{y\geq 0}  L(x,y) := c^Tx + y^T(b-Ax)  
\\& \le  & d^* :=  \min\limits_{y\geq 0}\max\limits_{x\geq 0}  L(x,y)
\\&= &  \min\limits_{y\geq 0}\max\limits_{x\geq 0}  b^Ty + x^T(c-A^Ty) 
\\&=& \min\limits_y \  \{ b^Ty : A^T y \ge c, y \ge 0 \}.
\end{array}   \qquad (\cD)
\end{equation}
Since $p^*$ is finite, strong duality holds for both, i.e.,~$p^*=d^*$ and both
are attained. And we let the set of dual feasible and
optimal solutions be defined by, respectively,
\[
\cY := \left\{y \in \Rmp : A^T y \ge c \right\}, \quad
\cY^* := \left\{y \in \Rmp : A^T y \ge c, \ b^Ty=p^* \right\}.
\]
Let $y^* \in \cY^*$ be a dual optimal vector associated with the constraint $Ax\le b$. 
And, using strong duality we conclude that the optimal value function
$p^*(b)$ is a minimum of linear functions of $b$ and is a non-decreasing 
piecewise linear concave function where it is finite (on its domain). 
Moreover, following the notation in \cite{Gal:86},
the \textdef{shadow price} of the $i$-th resource and resulting marginal
inequality are defined as follows, provided  that 
the partial derivative exists:
\begin{equation}
\label{eq:ithshadowpr}
y^*_i = \frac{\partial p^*(b)}{\partial b_i} = 
  \lim_{\Delta b_i\to 0} \frac{p^*(b_i+\Delta b_i) - p^*(b)}{\Delta
b_i},
\quad
p^*(b_i+\Delta b_i) - p^*(b)  \leq y_i\Delta b_i.
\end{equation}
Hence the shadow price $y_i^*$ provides a measure of marginal change in
the optimal value $p^*$ with respect to a change in the availability of
the $i$-th resource $b_i$, i.e.,~$y_i$ is the maximum amount the
decision maker would be willing to pay for one extra unit of the $i$-th
resource. In fact, in this differntiable case, it is interpreted that the 
selling and buying prices of the $i$-th resource are equal 
\[
\text{(net new profit)  } \ p^*(b_i+\Delta b_i) - y_i\Delta b_i =s p^*(b)  \ 
\text{  (old profit)},\quad
\text{for small enough changes  } \Delta b_i.
\]

In the case that the optimal solution of the primal is nondegenerate,
it is known that the partial derivatives exist
and that the dual multiplier vector $y^*$ is the gradient
\[
y^*_i = 
\frac{\partial p^*(b)}{\partial b_i} ,  \ \forall i =1, \ldots, m, \quad
y = \nabla p^*(b).
\]
That is, all resources have equal selling and buying prices.
When a primal optimal solution is degenerate, the dual $(\cD)$ may admit multiple optimal solutions. 
As a result, shadow prices are no longer guaranteed to be unique, a point emphasized in the literature.
For example, \cite{10.2307/2490273} highlights the importance of distinguishing 
``gain in having one more unit of a resource"  from 
``loss in having one less unit of a resource". 
This distinction leads to the concepts of \textdef{two-sided shadow prices},
namely,  \textdef{left and right shadow prices}, which distinguish between the \emph{gain} 
and \emph{loss} associated with a resource.
\Cref{prop:directional_shadow} captures this distinction.
\index{left shadow price, $p_i^-$}
\index{$p_i^-$, left shadow price}
\index{right shadow price, $p_i^+$}
\index{$p_i^+$, right shadow price}
\begin{prop}\cite{MR589261,ho_2000}(Left/right shadow prices)
\label{prop:directional_shadow}
Let $\cY^*$ be the set of optimal solutions to $\cD$, the dual of~\eqref{eq:mainprob}.
Then the left and the right shadow prices are, respectively,
\[
p_i^-= \max \{y_i : y\in \cY^* \}, \quad \text{and} \quad
p_i^+ = \min \{y_i : y\in \cY^*\}, \quad i=1,\ldots,m.
\]
\end{prop}
Various interpretations of the left and right shadow prices are
presented in the literature. We consider the inequality in
\cref{eq:ithshadowpr} represented as
\begin{equation}
\label{eq:ithshadowprineq}
\text{(new profit)  } p^*(b_i+\Delta b_i) - y_i\Delta b_i \leq  p^*(b)
   \text{   old profit  }\, \forall \Delta b_i.
\end{equation}
The right shadow price, $p_i^+$, is interpreted as the \textdef{maximum 
buying price} of the $i$-th resource; while
the left shadow price, $p_i^-$, is referred to as the \textdef{least 
selling price} of the $i$-th resource \cite{Gal:86, Akgul84_shadow}.
In \cite{Uzawa58_oppCost}, these quantities are referred to
as upward opportunity and downward opportunity costs, respectively.
If the two costs are equal, they are referred to as the
opportunity cost.
\Cref{prop:directional_shadow_general} presents a generalization of
\Cref{prop:directional_shadow} to arbitrary changes in the entire
right-hand-side vector $b$ rather than changes in a single component of $b$.
\index{$f(b):=p^*(b)$, optimal value function}
\begin{prop}
\label{prop:directional_shadow_general}
Let $\cY^*$ be the set of optimal solutions to $\cD$, the dual of
\eqref{eq:mainprob}. Define the \textdef{optimal value function,
$f(b):=p^*(b)$}, and let $\Delta b \in \Rm$. 
Then  the left and right \textdef{directional derivatives} in the direction 
$\Delta b$ are given by
\begin{equation}
\label{eq:dirderives}
\textdef{$f^\prime_{-}(\Delta b)$} = \max \{ \<\Delta b, y\> : y\in \cY^* \},  \quad \text{and} \quad
\textdef{$f^\prime_{+}(\Delta b)$} = \min \{ \<\Delta b, y\> : y\in \cY^*\}.
\end{equation}
\end{prop}
\begin{proof}
The result follows from rewriting the minimization problem to a maximization
problem in {\cite[Lemma 6]{JANSEN199715}}.
\end{proof}
A vector $\Delta b \in \Rm$ with $f^\prime_{-}(\Delta b)\ne f^\prime_{+}(\Delta b)$ is called a  \textdef{breakpoint}~\cite{JANSEN199715}. 
A vector that is not a breakpoint is said to lie within a \textdef{linearity interval}.
Related to the directional derivative in
\Cref{prop:directional_shadow_general},  the dual optimal solutions are
known to characterize the \textdef{superdifferential, $\partial^+$}, of the concave 
optimal value function $p^*(b)$.  (See  e.g.,~\cite[Theorem
23.5]{Rockafellar:70} for the equivalent statements for subdifferentials
of convex functions.) For $b$ in the \textdef{domain of $p^*$}, 
we get $\cY^* = \partial^+ p^*(b)$, where the superdifferential is given by
\[
\partial^+ p^*(b) = \left\{y^* \,:\,
p^*(b+\Delta b) \le p^*(b) + \< y^*, \Delta b \>,  
	       \text{ for all $b+\Delta b $ in the domain of $p^*$}
       \right\}.
\]

\subsubsection{Classical Equivalences for Left and Right Shadow Prices}

The above three viewpoints are equivalent:
\begin{itemize}
\item Shadow prices (left/right),
\item Directional derivatives of the optimal value function $f(b)=p^*(b)$,
\item Economic marginal selling and buying prices.
\end{itemize}

Recall that $\cY^*$ denotes the dual optimal set and 
 $e_i$ is the $i$-th unit vector in $\Rm$. 
\Cref{tab:shadowequivs} provides a comprehensive side-by-side comparison of these three perspectives for both left and right perturbations. 
\begin{table}[H]
\centering
\small
\begin{tabular}{lll}
\toprule
Concept & Left side & Right side\\
\midrule
Shadow price & $p_i^-=\max\{y_i:y\in \cY^*\}$ & $p_i^+ = \min\{y_i:y\in
\cY^*\}$\\

\makecell[l]{Directional derivative\\in direction $e_i$} &
$f_-'(e_i)=\max\{y_i:y\in \cY^*\}$ &
$f_+'(e_i)=\min\{y_i:y\in \cY^*\}$\\
\midrule

Economic interpretation & \makecell[l]{Least selling price\\of resource $i$} &\makecell[l]{Maximum buying price\\of resource $i$} \\ [1.5ex]

Meaning &\makecell[l]{Small decrease in $b_i$\\(loss of resource)} & 
\makecell[l]{Small increase in $b_i$\\(gain of resource)} \\ [1.5ex]

Market interpretation & 
\makecell[l]{Minimum amount you would accept\\to give up one unit of the resource} & 
\makecell[l]{Maximum amount you would pay\\for one additional unit of the resource} \\ [2ex]
\midrule

Nondegenerate case & $p_i^-=y_i^*$ & $p_i^+=y_i^*$\\
When differentiable & $p_i^-=p_i^+=\frac{\partial p^*}{\partial b_i}$ & Same\\
\bottomrule
\end{tabular}
\caption{Equivalences between dual optimal set, directional derivatives, and economic interpretations for left and right shadow prices.}
\label{tab:shadowequivs}
\end{table}

\index{left shadow price, $p_i^-$}
\index{$p_i^-$, left shadow price}
\index{right shadow price, $p_i^+$}
\index{$p_i^+$, right shadow price}
From the variational properties of the optimal value function $f(b)$, its one-sided directional derivatives along the standard basis vector $e_i$ establishes the left and right shadow prices. 
\Cref{tab:shortshadowsummary} summarizes these dual-optimal, differential, and economic interpretations.
\begin{table}[ht]
\centering
\small
\begin{tabular}{llll}
\toprule
\makecell[c]{Resource $i$} & 
\makecell[c]{Dual-optimal\\characterization} & 
\makecell[c]{Derivative\\characterization} & 
\makecell[c]{Economic\\characterization} \\
\midrule
Left shadow price ($p_i^-$) & $\max_{y\in \cY^*} y_i$ & Left directional derivative $f_{-}'(e_i)$ & Least selling price\\
Right shadow price ($p_i^+$) & $\min_{y\in \cY^*} y_i$ & Right directional derivative $f_{+}'(e_i)$ & Maximum buying price\\
\bottomrule
\end{tabular}
\caption{Summary of shadow price equivalences.}
\label{tab:shortshadowsummary}
\end{table}

\index{Mangasarian-Fromovitz constraint qualification, \MFCQp}
\subsubsection{Mangasarian-Fromovitz Constraint Qualification,
\MFCQp, and Stability}
Since we assume that $p^*$ is finite, and the constraints are affine,
the fundamental theorem of \LP implies that strong duality holds for both the 
 primal and dual problems, i.e.,
\[
p^*=d^* \,\, \text{and both optimal values are \underline{attained}}.
\]
This holds for the \LP in symmetric form as well as for the following
\textdef{standard form \LPp}
\[
\max \{c^Tx \,:\, Ax=b, \, x\geq 0\}.
\]
The symmetric form can be put into standard form by introducing slack
variables, yielding $Ax+s=b, s\geq 0$.

\begin{definition} The \MFCQ holds for the symmetric form if strict
feasibility holds. The \MFCQ holds for the standard form if
$A$ is \emph{full row rank} and there exists $\hat x>0$ such that
$A\hat x=b$. 
\end{definition}
Note that \MFCQ holds for the standard form if strict feasibility holds 
and the affine constraints are linearly independent. By adding slack
variables, we see that the same statement is true if we have both equality and
inequality affine constraints, i.e.,~for $A_ex=b_e, A_lx\leq b_l,
\,x\geq 0$,
\[
(\MFCQp)\quad 
\exists \hat x \text{ such that } A_e\hat x=b_e, A_l\hat x< b_l,\, \,\hat x> 0,\,
A_e \text{  full row rank}.
\]

Stability of $\cP$ with respect to perturbations of the right-hand
side is equivalent to having a bounded optimal dual set $\cY^*$, which is, in turn, equivalent to having \MFCQp, see e.g.,~\cite{MR0489903,MR1842881} and
\cite[Theorem 1]{MR56:4815}.
Consequently, both directional derivatives
in~\cref{eq:dirderives} are finite-valued.
We see below that after \FR we have \MFCQp. Moreover, this then provides
alternative meaningful shadow prices.

\subsection{Properties of the Constraint System in the Absence of Strict Feasibility}

Major challenges in understanding how changes in problem data affect the optimal value often arises from the presence of degeneracy~\cite{Gal:86}. 
A common interpretation of degeneracy is that too many constraints are active at a point, leading to ambiguity in computing derivatives.
It is shown in \cite{ImWolk:22} that, for the problems in standard
form, the absence of strict feasibility results in \textdef{implicit redundancy} and \textdef{total degeneracy}.
In this section we study the properties 
when strict feasibility fails for the feasible set $\cX$ of
an \LP in symmetric form
\[
\cX = \{x \in \Rn : Ax \le b,  x \ge 0  \}.
\]
We begin by introducing a concept related to slack variables presented in the literature.

\begin{definition}\cite[Definition 2.5]{KaLoTeZi:83}
\label{def:impliciteq}
A constraint $\<a_k,x\> \le b_k$ is an \textdef{implicit equality} in
the system~$\cX$ if
\[
x\in \cX \implies \<a_k,x\> = b_k.
\]
\end{definition}


We now proceed with the  theorem of the alternative for the inequality system $\cX$ for  ongoing discussions. The following result can be obtained by introducing slack variables into the constraint $Ax\le b$ and applying \cite[Theeorem 3.1.3]{DrusWolk:16}.
\begin{theorem}[{\cite{DrusWolk:16}, Theorem of the alternative
}
]
\label{thm:thmalt_ineq}
For the feasible system $\{x \in \Rn : Ax \le b,  x \ge 0\}$ exactly one of the following holds.
\begin{enumerate}
\item There exists $\hat{x}$ satisfying \textdef{strict feasibility} 
$Ax <b$ and $x>0$;
\item There is a solution $\lambda$ such that
\begin{equation}
\label{eq:auxineq}
A^T\lambda \in \Rnp, \lambda \in \Rmp \setminus \{0\} \text{ and } \<b,\lambda\>=0.
\end{equation}
Moreover, $\supp(A^T\lambda)$ identifies the elements of $x$ that are fixed
at $0$, and
$\supp(\lambda)$ identifies the constraints $Ax\le b$ that are implicit equalities. 
\end{enumerate}
\end{theorem}
\begin{remark}
\label{rem:genthmalt}
\Cref{thm:thmalt_ineq} is a special case of a more general theorem of the alternative, e.g.,~\cite{DrusWolk:16}, i.e.,~let $K$ be a closed 
convex cone for the partial order
$Bx\preceq_K d, d-Bx \in K$. Then the alternatives are
\begin{enumerate}
\item There exists $\hat{x}$ satisfying \textdef{strict feasibility} 
$Bx \prec_K d,\, (d-Bx\in \Int K)$.
\item
There is a solution to
\[
B^Ty = 0, \, 0\neq y\succeq_{K^+} 0,\, \langle d,\, y\rangle = 0,
\]
where $K^+$ is the nonnegative polar (dual) cone.
\end{enumerate}
\Cref{thm:thmalt_ineq} corresponds to the special case in which
\[
B = \begin{bmatrix} A \cr -I \end{bmatrix}, \, K=K^+=\Rmp\times \Rnp, \,
d = \begin{pmatrix} b \cr 0 \end{pmatrix}.
\]
The special case for the standard form corresponds to
\[
B = \begin{bmatrix} A \cr -I \end{bmatrix}, \, K=0\times \Rnp, \, 
 K^+=\Rm \times \Rnp, \,
d = \begin{pmatrix} b \cr 0 \end{pmatrix}.
\]
\end{remark}

\begin{example}
\label{example:prelimExample}
Consider $\cX$ with the data 
\[
A := \begin{bmatrix}
4 & 0 & 0 & 1 & 2 \\
-1 & -3 & -3 & 0 & 0 \\
-4 & 0 & 0 & 2 & 0
\end{bmatrix}, \
b := \begin{pmatrix}
1 \\ 3 \\ -1
\end{pmatrix}, \
\lambda := \begin{pmatrix}
1 \\ 0 \\ 1
\end{pmatrix} .
\]
The point $\bar{x} = \begin{pmatrix}
0.25 & 0 & 0 & 0 & 0 \end{pmatrix}^T$ is a feasible solution.
Then $A^T\lambda = \begin{pmatrix}
0 & 0 & 0 & 3 & 2
\end{pmatrix}^T$
implies that $x_1, x_2, x_4$ and $s_1, s_3$ are fixed at $0$. 
Hence after so-called \FRp, e.g.,~\cite{DrusWolk:16}, we have the equivalent system
\[
\begin{bmatrix} 4 &0 &0 \\ -1 & -3 & -3  \\ -4 & 0&0  \end{bmatrix} 
\begin{pmatrix} x_1 \\ x_2 \\ x_3 \end{pmatrix} 
\begin{array}{c} =  \\ \le \\ = \end{array}
\begin{pmatrix} 1 \\ 3 \\ -1 \end{pmatrix}.
\]
Note that the first equality is a multiple of the last equality, i.e., either the first or the last equality is redundant. 
After discarding the last equality, we have the equivalent simplified
system
\[
\begin{bmatrix} 4 &0 &0 \\ -1 & -3 & -3   \end{bmatrix} 
\begin{pmatrix} x_1 \\ x_2 \\ x_3 \end{pmatrix} 
\begin{array}{c} =  \\ \le  \end{array}
\begin{pmatrix} 1 \\ 3  \end{pmatrix}.
\]
The vector $\begin{pmatrix} 0.25 & 1 &1 \end{pmatrix}^T$ is a strictly feasible solution to the facially reduced system.
\end{example}



We now develop a set of properties derived from \Cref{thm:thmalt_ineq}.
In particular, \Cref{item:xfixedsfixed} of \Cref{prop:propertyFineq} shows that 
every instance that fails strict feasibility must result in at least one implicit equality constraint; see \Cref{def:impliciteq}.


\begin{prop}
\label{prop:propertyFineq}
Let $\cX$ fail strict feasibility. 
Then the following properties hold.
\begin{enumerate}
\item \label{item:Doptunbounded} $\cY^*$ is unbounded.
Moreover, a solution $\lambda$ to \eqref{eq:auxineq} yields a recession
direction within the optimal set $\cY^*$.
\item 
\label{item:xfixedsfixed}
If a variable $x_i$ is fixed at $0$ for some index $i$,  then there is a slack variable $s_j$ that is also fixed at~$0$ for some index $j$.
\item \label{item:impliEqu}
An implicit equality constraint always exists.
\item \label{item:impRedimpEq}
There is an implicit equality that is implicitly redundant.
\end{enumerate}
\end{prop}
\begin{proof}
Suppose that $\cX$ fails strict feasibility. 
Let $\lambda$ be a solution to \eqref{eq:auxineq}.
We show that a solution $\lambda$ indeed provides a recession direction of the unbounded dual optimal set. 
Let $y^*$ be a dual optimal solution. 
It is easy to verify that, for all $\alpha \ge 0$,
$y^* + \alpha \lambda $ satisfies
\[
y^* + \alpha \lambda \ge 0, \ A^T(y^* + \alpha \lambda) \ge c ,  \text{ and } \<y^* + \alpha \lambda, b\> = p^*.
\]
This shows that the dual optimal set is unbounded.

For \Cref{item:xfixedsfixed}, suppose that there is an element of $x$ that is fixed at $0$.
Then a solution $\lambda$ to \eqref{eq:auxineq} must satisfy $\supp(A^T\lambda) \ne \emptyset$.
Thus $\lambda \ne 0$ and this concludes that 
there is a component in the slack variable $s$ that is fixed at $0$.
\Cref{item:impliEqu} is a consequence of \Cref{item:xfixedsfixed}.

For \Cref{item:impRedimpEq}, we first convert the inequalities $Ax\le b$ into equalities. Let $\bar{A}:= \begin{bmatrix}
A & I \end{bmatrix}$ denote the matrix obtained by augmenting $A$ with columns associated with the slack variables, i.e., $\bar{A} \begin{pmatrix} x \\ s \end{pmatrix}=b$, with $x,s\ge 0$. 
Without loss of generality, after permuting the columns and rows of $A$ when necessary, we assume that $\bar{A}$ has the structure
$\bar{A} =\begin{bmatrix}
A_> & A_= & \begin{bmatrix} I_> & 0 \\ 0 & I_= \end{bmatrix}
\end{bmatrix}$, 
so that the variables within $x$ that are fixed at $0$ are associated with the submatrix $A_=$, while the slack variables that are fixed at $0$ are associated with the submatrix $\begin{bmatrix}
0\\ I_= \end{bmatrix}$.
Let $A_\FRp$ be the matrix obtained after \FRp. Without loss of generality, we assume that the structure $A_\FRp$ shown in \Cref{fig:FRstruct}.
\begin{figure}[h]
\centering
\includegraphics[height=1.5cm]{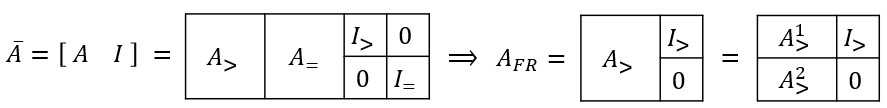}
 \captionsetup{width=0.85\textwidth}
 \caption{The data matrix $\bar{A} = \begin{bmatrix} A  & I
\end{bmatrix}$ and the reduced matrix $A_\FRp$ obtained by removing
columns from $\bar{A}$ induced by \FRp.}
\label{fig:FRstruct}
\end{figure}
Then,  
$A_\FRp$ must contain at least one linearly dependent row due to implicit redundancy; see \cite{ImWolk:22}.
We note that a nontrivial linear combination of rows of 
$\begin{bmatrix} A^1_> & I_> \end{bmatrix} $ cannot produce 
a row of $\begin{bmatrix} A^2_> & 0 \end{bmatrix} $ 
 due to the identity block $I_>$. 
Hence implicit redundant equalities are contained in the submatrix  $\begin{bmatrix} A^2_> & 0 \end{bmatrix}$. 
Note that the row of the submatrix  $\begin{bmatrix} A^2_> & 0 \end{bmatrix}$ belong to the set of implicit equalities.
\end{proof}

We make further observations regarding \Cref{fig:FRstruct}.
First, the converse of \Cref{item:xfixedsfixed}
of \Cref{prop:propertyFineq} does not hold.
For example, $\{ x\ge 0 : \<e,x\> \le 1 , \<-e,x\> \le -1\}$  has a feasible solution $x= \frac{1}{n}e$, yet its slack variables are fixed at $0$.
We emphasize that
it is impossible to have an instance of $\cX$ that contains a variable within $x$ fixed at $0$ and includes a point $\hat{x}$ such that 
$A\hat{x}<b$.


\Cref{prop:sufficient-Slater} below provides a condition that
guarantees strict feasibility: if  
$\cX$ can be represented using a \emph{positive} right-hand-side vector
$b$ then strict feasibility holds.
Note that many examples presented in the literature satisfy $b>0$;~see e.g., \cite{10.2307/2490273,Gal:86,KnolmayerGerhard1982Anot,EvansBaker07}.

\begin{prop}
\label{prop:sufficient-Slater}
Any system $\cX := \{x \ge 0: Ax \le b\}$ with $b >0$
satisfies strict feasibility.
Alternatively, 
$\cX$ that fails strict feasibility must have a nonpositive right-hand-side vector $b$. 
\end{prop}
\begin{proof}
Let $\cX$ be a system with the data  $b>0$. Then $x=0$ is strictly
feasible for the constraint~$Ax\le b$. By continuity we can choose a sufficiently small perturbation $\Delta x$ such that
$x+\Delta x>0$ and the perturbed point remains strictly feasible for both constraints.
\end{proof}

\section{Two-Sided Shadow Prices}
\label{sec:TwoSidePrice}

The relationships between degeneracy and shadow prices are well known in the literature; see, e.g.,~\cite{MR536349}.
However, the relationships between the absence of strict feasibility and shadow prices are seldom discussed in the literature.  
In this section we study the properties of the left and right shadow prices
resulting from the total degeneracy that arises
in the absence of strict feasibility.

\subsection{Shadow Prices of Implicit Equality Constraints}

The following \Cref{prop:leftShadow} shows that the left shadow price 
(least selling price) of the resource associated with each implicit 
equality constraint is infinity, i.e.,~the resource  
should not be sold under these circumstances.
\begin{prop}
\label{prop:leftShadow}
Suppose that $\cX$ fails strict feasibility. 
Let the $i$-th inequality, $\<a_i,x\> \le b_i$, be an implicit equality constraint.
Then $p_i^-= \infty$, i.e., the left shadow price does not exist.
\end{prop}
\begin{proof}
We provide two proofs under the assumption
that strict feasibility fails for $\cX$.
\begin{itemize}
\item
(Proof via unbounded dual optimal set)
Let $s_i$ be the slack variable fixed at $0$.
Then there exists a solution $\lambda$ to \eqref{eq:auxineq} such that
$\lambda_i >0$.
Then, \Cref{item:Doptunbounded} of \Cref{prop:propertyFineq}  and 
 \Cref{prop:directional_shadow} yield that $p_i^-= \infty$.
\item (Proof via showing infeasibility)
Consider a solution $\lambda$ to  \eqref{eq:auxineq}. 
Let $\<a_i,x\> \le b_i$ be an implicit equality constraint indicated by $\supp(\lambda)$.
Now consider the perturbed right-hand-side vector $b -\epsilon e_i$. 
Then \eqref{eq:auxineq}, with the perturbed  right-hand-side vector, admits a solution satisfying 
\[
A^T\lambda \in \Rnp, \lambda \in \Rmp \setminus \{0\} \text{ and } \<b -\epsilon e_i,\lambda\> < 0.
\]
The strict inequality, $\<b -\epsilon e_i,\lambda\> < 0$, follows since $\lambda_i > 0$. The vector $\lambda$ therefore results in a dual-improving ray
implying that the perturbed system is infeasible. 
\end{itemize}
\end{proof}

\Cref{prop:leftShadow} immediately yields a relationship between the breakpoints of the optimal value function 
\cite{JANSEN199715} and the implicit equalities within $\cX$. 
\begin{corollary}
\label{coro:alwaysTwosided}
Let $i$ be the index of an implicit equality constraint of $\cX$. 
Then $e_i$ is a breakpoint of the optimal value function.
\end{corollary}
\begin{proof}
By \Cref{prop:leftShadow}, $p_i^-= \infty$. 
Since every linear program contains a strict complementary primal-dual pair, 
we see that $p_i^+  \in [0, \infty)$.
\end{proof}

\index{short-selling} 
Short-selling in portfolio optimization problems  refers to the case in which a decision maker is allowed to take negative positions in an asset allocation. In other words, the decision maker is allowed to borrow an asset in order to increase allocations to other assets.
The shadow prices associated with the nonnegativity constraints can be 
used to gauge the potential benefits or risks of relaxing those constraints. 
Building on this concept, we now focus on the right shadow price. 
We use a solution of \eqref{eq:auxineq} to show that 
the degeneracy arising from the absence of strict feasibility 
can give rise to special right shadow prices that are $0$.

\begin{theorem}
\label{thm:shadowprice}
Suppose that strict feasibility fails for $\cX$. Then
every solution $\lambda$ of \eqref{eq:auxineq} results in at least one of the following cases:
\begin{enumerate}
\item \label{item:zero_shadow}
 There exists a resource $i \in \supp(\lambda)$
whose  right shadow price is $0$.
That is, $p_i^+ = 0$ and
allowing an extra unit of resource $i$ does not increase optimal profit;
\item \label{item:zero_profit}
 There exists a product $j\in \supp(A^T\lambda)$
for which short-selling does not  yield a profit.
\end{enumerate}
\end{theorem}
\begin{proof}
Let $(x^*,y^*)$ be a pair of strict complementary primal-dual optimal solutions. 
We partition index sets $\{1,\ldots, m\} = \cJ \cup \cJ^c$ and 
$\{1,\ldots, n\} = \cI \cup \cI^c$ 
to represent the following strict complementary optimal partition:
\[
\begin{array}{rclcl}
(b-Ax^*)+ y^* >0  && y^*(\cJ) >0  && y^*(\cJ^c) =0 \\
(A^Ty^*-c)+x^* >0 && x^*(\cI)=0 && x^*(\cI^c)>0  .
\end{array}
\]
Note that this partition is unique \cite{MR21:633}.

Now let $\lambda$ be a solution to \eqref{eq:auxineq}.
Since $\supp(\lambda)$ consists of the indices of inequalities in $Ax\le b$ that are implicit equalities, it follows that $\supp(\lambda) \subset \supp(\cJ)$.
Similarly, because $\supp(A^T\lambda)$ corresponds to variable indices of $x$ that are fixed at $0$,  
$\supp(A^T\lambda) \subset \supp(\cI)$ holds.
Thus, for a sufficiently small $\alpha >0$, the following strict inequalities hold:
\[
\begin{array}{rcl}
A^T (y^*-\alpha \lambda) > c &\text{and} &y^* -\alpha \lambda >0 .
\end{array}
\]
Note that $y^*-\alpha \lambda$ is a dual optimal solution since it remains dual feasible and the pair $(x^*,y^*-\alpha \lambda)$ satisfies strict complementarity.

Let 
\begin{equation}
\label{eq:argmax_ishadow}
\alpha^* := \max_{\alpha>0} \left\{ (y^* -\alpha \lambda ;z) : z = A^T (y^*-\alpha \lambda) -c \ge 0 \ , y^* -\alpha \lambda \ge 0 \right\} .
\end{equation}
We now consider the two possible ways in which the upper bound $\alpha^*$ can be attained in \eqref{eq:argmax_ishadow}.
If the maximum, $\alpha^*$, is attained by $y^*-\alpha \lambda  \ge 0 $, i.e.,  $(y^*-\alpha^* \lambda)_j=0$ for some $j \in \cJ$,  then 
$0=\min\{y_j : y\in \cY^*\}$. Thus the right shadow price of the $j$-th resource is $0$.
On the other hand, if the $\alpha^*$ 
is determined by $A^T(y^* - \alpha \lambda) \ge c$, i.e., $(A^T(y^* - \alpha \lambda)-c)_i=0$ for some $i\in \cI$, then
\[
0=\min \{ \left(A^T y^*-c \right)_i :    y^* \in \cY^*  \}.
\]
In other words, short-selling the $i$-th good does not offer an opportunity for profit.
\end{proof}

We note that the statement in \Cref{thm:shadowprice} is established under any solution $\lambda$ to \eqref{eq:auxineq}. 
The system \eqref{eq:auxineq} may have multiple solutions, a concept related to the notion of max-singularity degree; see \cite{ImWolk:22}.
Hence multiple zero shadow prices may be observed with different solutions to \eqref{eq:auxineq}.
We illustrate \cref{prop:leftShadow}
and \Cref{thm:shadowprice} in \Cref{example:examineShadowPrice} below. 
\begin{example}
\label{example:examineShadowPrice}
Given a vector $c \in \R^n$,
consider the problem 
\begin{equation}
\label{eq:exaampleProb}
p^* := \max_x  \ \{ c^Tx : Ax \le b, x \ge 0\},
\end{equation}
with $A,b$ defined in \cref{example:prelimExample}.
Let $\lambda=\begin{pmatrix} 1&0&1  \end{pmatrix}^T$, that is a solution to the system \eqref{eq:auxineq}.

Now, take $c=\begin{pmatrix} 1 & 0 &0 &0 &0  \end{pmatrix}^T$ in \eqref{eq:exaampleProb}.
We note that $x^*= \begin{pmatrix}
0.25 & 0 & 0 & 0 & 0
\end{pmatrix}^T$ is a feasible solution that achieves the objective value $0.25$.
Meanwhile $y^* = \begin{pmatrix}
0.25 &0 & 0 \end{pmatrix}^T$ is feasible to the dual \eqref{eq:dualProb} that attains the objective value $0.25$. Hence  $(x^*, y^*)$ is a pair of primal-dual optimal solutions. 
We note that 
$y^*_3 = 0$. Hence, the right shadow price with respect to the third constraint is $0$, i.e., $p_3^+=0$.
It is easy to check that $\{y^* + \alpha \lambda: \alpha \ge 0 \} \subseteq
\cY^*$.
Hence,  $p_1^- = p_3^-=\infty$.
We note that the first and third inequalities of $Ax \le b$ are implicit equality constraints.

Now consider \eqref{eq:exaampleProb} with $c=\begin{pmatrix} 1 & 0 &0 &1 &0  \end{pmatrix}^T$.
In this case, one can find that $p_1^+ = 0.5$, $p_3^+ = 0.25$, and note that $\supp(\lambda)=\{1,3\}$. This means that \Cref{item:zero_shadow} of \Cref{thm:shadowprice} does not apply.
Then by \Cref{thm:shadowprice}, there exists $j \in \supp(A^T\lambda) = \{4,5\}$ for which short-selling the $j$-th good yields no profit. In particular, the fourth good satisfies this property, since
$\bar{y} = \begin{pmatrix} 0.5&0 &0.25 \end{pmatrix}^T \in \cY^*$ and
$A^T\bar{y}-c = \begin{pmatrix} 0 & 0 & 0 & 0 & 1 \end{pmatrix}^T$.
\end{example}

\subsection{
Two-Sided Shadow Prices Resulting from Specific Modelling Choices
}

In this section we examine modelling approaches that lead to 
lack of strict feasibility and, consequently, to total degeneracy.
In practical applications, the formulation of problems is frequently constrained by the input requirements imposed by specific solvers.
For instance, a solver may only accept nonnegative variables or require constraints to be expressed as inequalities. 
These implementation-driven restrictions can force the modeller to deviate from the most natural formulation of the problem, potentially introducing implicit redundancies. 
This challenge is also addressed in \cite[page 4]{KaLoTeZi:83}, which notes that
``formulating the problem in such a way as to make it manageable for a specific solution method will interfere in a nontrivial way with the interests of a good representation of the real world system.''.

It is shown in \cite{ImWolk:22} that 
decomposing a free variable $x$ into the difference of two nonnegative variables, i.e.,
\begin{equation}
\label{eq:xfreeBreakup}
x \text{ free } \iff x = x^+-x^- , \text{ where } x^+,x^- \ge 0,
\end{equation}
results in total dual degeneracy 
as this operation results in an unbounded primal optimal set.
As a related decomposition, an equality constraint can be represented using two inequalities
\begin{equation}
\label{eq:ax=b_twoineq}
\<a,x\> = b \iff \<a,x\> \le b \text{ and } \<-a , x\> \le -b .
\end{equation}
Conversions of the type \eqref{eq:ax=b_twoineq} appear often in the literature where shadow prices are derived solely from constraints expressed in inequality form.
Clearly, using this representation causes the resulting formulation to fails strict feasibility.
Similarly, representing a free variable via a splitting into two nonnegative
variables has the same effect on the dual (i.e., total dual  degeneracy). 
More generally, a system of equations has an alternative representation:
\[
Ax = b \iff 
\begin{bmatrix} A\\ -A \end{bmatrix} x\le \begin{pmatrix}
b\\ -b
\end{pmatrix} .
\]
This formulation then induces the corresponding dual constraints
\[
\begin{bmatrix} A^T & -A^T \end{bmatrix} y = c, \  y \ge 0.
\]
Note that we can interpret the dual variable $y$ as 
$y = \begin{pmatrix} y^+ \\ y^- \end{pmatrix}$, where $y^+, y^- \ge 0$.
This transformation mirrors the decomposition described in \eqref{eq:xfreeBreakup}.

\subsection{Shadow Prices of Facially Reduced Problems}

We have shown in 
\Cref{item:impliEqu} of \Cref{prop:propertyFineq} that an implicit equality constraint always exists when strict feasibility of $\cX$ fails. This implies that the problem obtained by a \FR process must contain at least one equality constraint; moreover, at least one of these equalities is redundant.
Let $\cX^\text{ineq}$ denote the feasible set represented solely by inequalities after removing variables fixed at $0$, and let $\cX^\text{ineq+eq}$ denote the feasible set obtained by additionally enforcing the implicit equality constraints, again after removing variables fixed at $0$.
Although the two sets, $\cX^\text{ineq}$ and $\cX^\text{ineq+eq}$, coincide as a set of points, perturbations of their right-hand-side vectors have fundamentally different interpretations.
Perturbing $\cX^\text{ineq}$ corresponds to translating halfspaces, whereas perturbing $\cX^\text{ineq+eq}$, which includes enforced equalities, corresponds to translating hyperplanes.
In \Cref{example:FR_dualmultiplier}, we illustrate how perturbing these two representations leads to different scenarios. 

\begin{example} 
\label{example:FR_dualmultiplier}
Consider the following instance of $\cX$:
\[
\cX = \{x \ge 0: Ax\le b \}, \ 
A = \begin{bmatrix}
1 & 1& 1 \\ 0 & -1 & -1 \\ 1 & 0 & 1 
\end{bmatrix}, 
b = \begin{pmatrix}
1 \\ -1 \\ 2
\end{pmatrix}.
\]
Then $\lambda = \begin{pmatrix}
1 \\ 1 \\ 0 \end{pmatrix}$ is a solution to \eqref{eq:auxineq}, and thus $x_1$ is fixed at $0$ and the first and second inequalities are implicit equalities. After \FRp, 
the set reduces to 
\[
\cX^\text{ineq+eq} := \left\{ (x_2, x_3) \ge 0 \ : \ 
\begin{bmatrix}
 1& 1 \\  -1 & -1 \\  0 & 1 
\end{bmatrix} 
\begin{pmatrix} x_2\\ x_3 \end{pmatrix}
\begin{array}{c} = \\ = \\ \le \end{array} 
\begin{pmatrix} 1\\ -1 \\ 2 \end{pmatrix}
\right\}.
\]

\begin{figure}[ht]
\centering

\begin{minipage}{0.50\textwidth}
\centering
\begin{tikzpicture}[scale=0.8, transform shape]
\begin{axis}[
    axis lines=middle,
    xmin=-0.0, xmax=1.2,
    ymin=-0.2, ymax=2.4,
    xlabel={$x_2$},
    ylabel={$x_3$},
    grid=both,
    axis equal,
]

\addplot[
    fill=gray!20,
    draw=none,
    domain=0:2.2
]
{2} \closedcycle;

\addplot[
    thick,
    blue,
]
coordinates {(0,1) (1,0)}
node[pos=0.6, xshift = 25pt, yshift=10pt] {$x_2 + x_3 = 1$};

\addplot[
    dashed,
    red,
]
coordinates {(0,1) (1,0)}
node[pos=0.6, xshift = 25pt, yshift=25pt] {$-x_2 - x_3 = -1$};


\addplot[
    only marks,
    mark=*,
]
coordinates {(0,1) (1,0)};

\end{axis}
\end{tikzpicture}

\caption*{(a) Representation using implicit equalities ($\cX^\text{ineq+eq}$): the first and second inequalities are identified as implicit equalities.}
\end{minipage}
\hfill
\begin{minipage}{0.45\textwidth}
\centering

\begin{tikzpicture}[scale=0.8, transform shape]
\begin{axis}[
    axis lines=middle,
    xmin=0, xmax=1.2,
    ymin=-0.3, ymax=2.4,
    xlabel={$x_2$},
    ylabel={$x_3$},
    grid=both,
    axis equal,
]

\addplot[
    fill=gray!20,
    draw=none,
    domain=0:2.2
]
{2} \closedcycle;

\addplot[
    fill=red!25,
    draw=red,
    opacity=0.3,
]
coordinates {
    (0,1)      
    (1,0)      
    (2.2,0)    
    (2.2,2.4)  
    (0,2.4)    
};

\addplot[
    fill=blue!25,
    draw=blue,
    thick,
]
coordinates {
    (0,0)
    (1,0)
    (0,1)
};

\addplot[
    thick,
    blue,
]
coordinates {(0,1) (1,0)}
node[pos=0.5,  xshift=-20pt, yshift=-18pt] {$x_2+x_3\le 1$};

\addplot[
    thick,
    red,
    dashed,
]
coordinates {(0,1) (1,0)}
node[pos=0.2, xshift=45pt, yshift=5pt] {$x_2+x_3\ge 1$};


\addplot[
    only marks,
    mark=*,
]
coordinates {(1,0) (0,1)};

\end{axis}
\end{tikzpicture}
\caption*{(b) Representation using inequalities~($\cX^\text{ineq}$): the equivalent representation retains these constraints as inequalities.}
\end{minipage}

\caption{Illustration of the effect of \FR on the representation of the feasible set. }
\end{figure}

For a sufficiently small $\epsilon$,
perturbing $x_2+x_3=1+\epsilon$ translates the line segment. However,  enforcing one of $x_2+x_3=1+\epsilon$ and $-x_2-x_3=-1+\epsilon$ renders the system infeasible.
On the other hand, perturbing either of the inequalities $x_2+x_3\le 1 + \epsilon$ or $x_2+x_3\ge 1 + \epsilon$ translates the associated halfspaces; depending on the sign of $\epsilon$, the perturbed set may or may not be empty. 
\end{example}

As seen in \Cref{example:FR_dualmultiplier}, perturbing a component of the data vector $b$ corresponding to an implicit equality leads to infeasibility. Nevertheless, once equalities are enforced, it is possible to identify a class of perturbation that preserves feasibility.  
To this end, we recall the structure of the data matrix 
$A_\FR = \begin{bmatrix}
A_>^1 & I_> \\ 
A_>^2 & 0 
\end{bmatrix}$ defined in \Cref{fig:FRstruct}.
We consider the system 
\begin{equation}
\label{eq:FRsystem}
\begin{bmatrix}A_>^1 \\A_>^2 \end{bmatrix} x  
 \ \ \begin{matrix} \le \\ = \end{matrix} \  
\begin{pmatrix} b^1 \\ b^2 \end{pmatrix} .
\end{equation}
Since this system holds strict feasibility, any arbitrarily small perturbations to $b^1$ do not render it infeasible.  
As for the implicit equalities, it is shown in \cite[Proposition 3.14]{ImWolk:22} that any small perturbations to $b^2$ taken from $\range(A_>^2)$  do not result in infeasibility. 
Hence, 
\[
p^*\left(b+ \begin{pmatrix} \phi^1 \\ \phi^2 \end{pmatrix} \right) >-\infty,  \ \text{ for  } 
\phi^1 \in \R^{m_1}, \phi^2 \in \range( A_>^2)  \text{ and } \phi^1, \phi^2 \text{ small in norm}.
\]
Similarly shown in \cite{ImWolk:22}, perturbing the vector $b$ by a solution vector $\lambda$ to \eqref{eq:auxineq} results in infeasibility. 
Note that any vector $z$ satisfying $A^Tz \ge 0, z\ge 0, \<b,z\> <0$ certifies infeasibility of $\cP$.
Consequently, $p^*(b - \epsilon \lambda) = -\infty$,
since 
$A^T\lambda \ge 0, \lambda\ge 0$, and $\<b-\epsilon \lambda,\lambda\> <0$
hold. 
We also note that, decomposing $\lambda = \begin{pmatrix}
\lambda^1 \\ \lambda^2 \end{pmatrix}$ according to \eqref{eq:FRsystem}, $\lambda^2 \in \range(A_<^2)^\perp$ since $\lambda^T A_\FR = 0$.

The two representations, $\cX^\text{ineq}, \cX^\text{ineq+eq}$, carry  different implications for the interpretation of the dual multipliers. 
The dual multipliers associated with equality constraints within $\cX^\text{ineq+eq}$ are no longer restricted to be nonnegative.
This naturally raises questions about whether these unrestricted multipliers can still be interpreted as shadow prices and whether classical sensitivity analysis remains applicable.
How should these unrestricted multipliers be interpreted, and do they retain a meaningful economic interpretation in relation to the original inequality-based representation of the feasible set?

\subsection{Application to Capacitated Network Flow}
\label{sec:networkAppl}

In this section we present an example of a network flow problem that fails  strict feasibility.
We illustrate the results established above using this example.
Network flow problems have a wide range of applications, including  electricity transmission network; see, e.g.,~\cite{MadryAleksander2016CMFw,
MadryAleksander2013NCPw,GaoYu2023FDEF,ChristianoPaul2011Efls}.
In this context, flow (power) must be routed through a network in such a way that transmission constraints are met, while staying under limits on the capacity of flow.  
The goal is to optimize the distribution of electricity flow across a network, maximizing profits and ensuring that power is delivered where it is needed.
This problem can be modelled as a capacitated network flow problem with a set of nodes representing intermediate points, and arcs presenting flows allowed between two nodes. 
Shadow prices can be used to determine the value of additional resources or capacity in the network, 
providing insights into pricing decisions.

To formulate the problem as an \LPp, 
we let $A_N$ denote the node-arc incidence matrix,  where
\[
(A_N)_{i,j} = \begin{cases}1 & \text{if $i$ is the head of the $j$-th arc,}  \\ 
-1 & \text{if $i$ is the tail of the $j$-th arc,} \\ 0 & \text{otherwise.}
\end{cases}
\]
We let $b_N$ denote the vector where $i$-th element corresponds to the capacity bound of the $i$-th node. 
We consider a flow problem with $5$ nodes ($\{v_i\}_{i=1}^5$) and $7$ arcs ($\{(v_1,v_2) , (v_2,v_1) , (v_4,v_1) , (v_3,v_4) , (v_2,v_3) ,$ $(v_2,v_4) , (v_4,v_5) \}$)
and label these arcs $x_1, \ldots, x_7$, respectively.

\begin{figure}[h]
\centering
    \begin{subfigure}[t]{0.45\textwidth}
        \centering
\begin{tikzpicture}[      mycircle/.style={         circle,         draw=black,         fill=gray,         fill opacity = 0.3,         text opacity=1,         inner sep=0.5pt,       minimum  size=20pt,          font=\small},      
 myarrow/.style={-Stealth},       
 node distance=0.6cm and 1.2cm       ,
 arrow/.style = {%
    draw=black!100,
    -{Triangle[length=1mm]},
    shorten >=0mm, shorten <=0mm,
    }
   ]

      \node[mycircle] (c1) {$v_1$:8};
      \node[mycircle,below right=of c1] (c2) {$v_4$:-5};
      \node[mycircle,above right=-0.2cm and 1.5cm  of c2] (c3) {$v_5$:2};
      \node[mycircle,above right=of c1] (c4) {$v_2$:2};
      \node[mycircle,below right=-0.1cm  and 1.5cm of c4] (c5) {$v_3$:-4};

\draw[arrow](c1) to [bend left,looseness=1.1] node[above] {9} (c4);
\draw[arrow](c4) to [bend left,looseness=1.1] node[above] {5} (c1);
\draw[arrow](c2) to node[below]{2} (c1);
\draw[arrow](c2) to node[below]{4} (c3);
\draw[arrow](c4) to node[above]{4} (c5);
\draw[arrow](c5) to node[below]{5} (c2);
\draw[arrow](c4) to node[right]{8} (c2);
    \end{tikzpicture}
            \caption{Network before \FRp: the integers on the the arcs represent the maximum capacity of the each arc; the integers in the gray nodes indicate the upper bounds of capacities of nodes.}
            \label{fig:subfig_origNetwork}
    \end{subfigure}%
    ~ 
    \begin{subfigure}[t]{0.45\textwidth}
        \centering
\begin{tikzpicture}[      mycircle/.style={         circle,         draw=black,         fill=gray,         fill opacity = 0.3,         text opacity=1,         inner sep=0.5pt,       minimum  size=20pt,          font=\small},      
 myarrow/.style={-Stealth},       
 node distance=0.6cm and 1.2cm       ,
 arrow/.style = {%
    draw=black!100,
    -{Triangle[length=1mm]},
    shorten >=0mm, shorten <=0mm,
    }
   ]
      \node[mycircle] (c1) {$v_1$:8};
      \node[mycircle,below right=of c1] (c2) {$v_4$:-5};
      \node[mycircle,above right=-0.2cm and 1.5cm  of c2] (c3) {$v_5$:2};
      \node[mycircle, above right=of c1] (c4) {$v_2$:2};
      \node[mycircle,red, below right=-0.1cm  and 1.5cm of c4] (c5) {$v_3$:-4};

\draw[arrow](c1) to [bend left,looseness=1.1] node[above] {9} (c4);
\draw[arrow](c4) to [bend left,looseness=1.1] node[above] {5} (c1);
\draw[arrow, red, dashed](c2) to node[below]{2} (c1);
\draw[arrow](c2) to node[below]{4} (c3);
\draw[arrow](c4) to node[above]{4} (c5);
\draw[arrow,red, thick,dashed](c5) to node[below]{0} (c2);
\draw[arrow](c4) to node[right]{8} (c2);
    \end{tikzpicture}
            \caption{Network after \FRp: indicated by the red dashed lines, the flows on arcs $(v_3,v_4)$ and $(v_4,v_1)$ are fixed at $0$ and $2$, respectively; indicated by the red circle, the flow constraint at the node $v_3$ is tight.}
            \label{fig:subfig_FRnetwork}
    \end{subfigure}
\caption{A capacitated network}
\label{fig:network2}
\end{figure}

We define $\cX_{N} = \{x \in \R^{7} : A_N x  \le b_N, 0 \le x \le u\}$ with the following data:
\[
A_N = \begin{blockarray}{cccccccc}
(v_1,v_2) & (v_2,v_1) & (v_4,v_1) & (v_3,v_4) & (v_2,v_3) & (v_2,v_4) & (v_4,v_5) \\
\begin{block}{[ccccccc]c}
1 & -1 &-1 && && & \textcircled{1}\\
-1 & 1 &  &&1&1&&\textcircled{2}\\
 &  & &1&-1&&&\textcircled{3}\\
 &  & 1&-1 &&-1&1&\textcircled{4}\\
 &  & &&&&-1&\textcircled{5}\\
\end{block}
\end{blockarray}, \ 
b_N = \begin{pmatrix} 8\\2\\-4\\-5\\2 \end{pmatrix}
\] 
and
\[
u = \begin{pmatrix} 9&5&2&5&4&8&5 \end{pmatrix}^T . 
\]
Then $\cX_N$ represents the network in \Cref{fig:subfig_origNetwork}.

Let $c = -e \in \R^7$, $A = \begin{bmatrix} A_N \\ I \end{bmatrix}$ and $b=\begin{pmatrix} b_N \\ u \end{pmatrix}$.
We write the problem in the form given in \eqref{eq:mainprob}:
\[
p^* = \min_x \left\{ \<c, x\> : x \in \R_+^{7} , 
\begin{bmatrix} A_N \\ I \end{bmatrix} x 
\le 
\begin{pmatrix} b_N \\ u \end{pmatrix} \in \R^{12} \right\} .
\]
The optimal value of this instance is $p^*= -16$  and  $y^*= e_2+ 2e_3+2e_4\in \R^{12}$ is a dual optimal point.

The vector 
$\lambda = e_3+e_{10} \in \R^{12}$  is a solution to \eqref{eq:auxineq}.
Since $\supp(A^T\lambda)=\{4 \}$, the flow on the arc $(v_3,v_4)$ is fixed at $0$.
Moreover, since $\supp(\lambda) = \{3,10\}$, the flow at the node~$v_3$ ($x_4-x_5 \le -4$) and the arc capacity of~$x_3$ ($x_3\le u_3=2$) have the fixed values over all feasible solutions. 
The fixed arc flows and the implicit equality are demonstrated in 
\Cref{fig:subfig_FRnetwork}.
This configuration of $\lambda$ allows us to interpret the instance in terms of shadow prices. 
By \Cref{prop:leftShadow}, perturbing either constraints 
\[
x_4-x_5 \le -4-\epsilon \text{ or } x_3\le 2 -\epsilon
\]
for $\epsilon>0$ results in an infeasible system, i.e., the left shadow prices of these two constraints are~$\infty$.
We note that $p_{10}^{+}=0$ since 
$y^*$ is a dual optimal point with $y^*_{10} = 0$.
This implies that relaxing the tenth inequality, $x_5 \le 4$, does not marginally improve the primal optimal value. 
We also note that $10 \in \supp(\lambda)$, which is consistent with the statement shown in \Cref{thm:shadowprice}.

We recall that an implicit equality is an implicit redundant constraint; see \Cref{item:impRedimpEq} of \Cref{prop:propertyFineq}.
Here, we see that this is indeed the case. 
Note that $x_4$, corresponding to the arc $(v_3,v_4)$,  is a variable having the fixed value of $0$.
Let $A'$ be the submatrix of $A$ after removing the column associated with $(v_3,v_4)$, the fourth column. 
We then see that the third row of $A'$ is a constant multiple of the tenth row of $A'$. That is, either the third inequality of the tenth inequality of $Ax\le b$ is an implicit redundant equality.

\section{Conclusions}

We revisited the well-known concepts of degeneracy and shadow prices and
 established a deeper connection between the absence of strict feasibility and two-sided shadow prices.
In particular, we demonstrated that the absence of strict feasibility is the primary driver behind the occurrence of two-sided shadow prices.
Specifically, implicit equalities---whether arising naturally or through modelling choices---induce total degeneracy and an unbounded dual optimal $\cY^*$. 
Consequently, every such constraint is associated with a breakpoint of the optimal value function, and its left shadow price diverges to infinity ($p_i^-=\infty$). Economically, this means that the resource should not be reduced, as marginal decrease immediately results in infeasibility.
Furthermore, we showed that the absence of strict feasibility
necessarily leads to at least one of the following outcomes: 
a) a resource having the $0$-right shadow price, or b) an asset whose
short-selling yields no marginal profit.
Extending these results to the convex case, along the lines of \cite{w5,w10}, remains an interesting direction for future research.
A further direction of research is to investigate how the choice of representing implicit equalities---as equalities or as inequalities---affects the economic interpretations of dual multipliers and classical sensitivity analysis.

\newpage

\appendix

\newpage

\cleardoublepage


\cleardoublepage 




\bibliographystyle{plain}


\bibliography{.master,.psd,.edm,.qap,.haesol} 

\def\udot#1{\ifmmode\oalign{$#1$\crcr\hidewidth.\hidewidth
  }\else\oalign{#1\crcr\hidewidth.\hidewidth}\fi} \def\cprime{$'$}
  \def\cprime{$'$} \def\cprime{$'$} \def\cprime{$'$}
\begin{thebibliography}{10}

\bibitem{Akgul84_shadow}
Mustafa Akgul.
\newblock A note on shadow prices in linear programming.
\newblock {\em The Journal of the Operational Research Society},
  35(5):425--431, 1984.

\bibitem{BT97}
D.~Bertsimas and J.~Tsitsiklis.
\newblock {\em Introduction to Linear Optimization}.
\newblock Athena Scientific, Belmont, MA, 1997.

\bibitem{ChristianoPaul2011Efls}
Paul Christiano, Jonathan~A. Kelner, Aleksander Madry, Daniel~A. Spielman, and
  Shang-Hua Teng.
\newblock Electrical flows, laplacian systems, and faster approximation of
  maximum flow in undirected graphs.
\newblock In {\em Proceedings of the forty-third annual ACM symposium on Theory
  of computing}, pages 273--282, New York, NY, USA, 2011. ACM.

\bibitem{MR717219}
V.~Chv\'atal.
\newblock {\em Linear programming}.
\newblock A Series of Books in the Mathematical Sciences. W. H. Freeman and
  Company, New York, 1983.

\bibitem{DrusWolk:16}
D.~Drusvyatskiy and H.~Wolkowicz.
\newblock The many faces of degeneracy in conic optimization.
\newblock {\em Found. Trends Optim.}, 3(2):77--170, 2017.

\bibitem{DurJaSt:12}
M.~D{\"u}r, B.~Jargalsaikhan, and G.~Still.
\newblock The {S}later condition is generic in linear conic programming.
\newblock Technical report, University of Trier, Trier, Germany, 2012.

\bibitem{EvansBaker07}
James Evans and Norman Baker.
\newblock Degeneracy and the (mis)interpretation of sensitivity analysis in
  linear programming.
\newblock {\em Decision Sciences}, 13:348 -- 354, 06 2007.

\bibitem{MR536349}
T.~G\'al.
\newblock {\em Postoptimal analyses, parametric programming, and related
  topics}.
\newblock McGraw-Hill International Book Co., New York, 1979.
\newblock Translated from the German by Geoffrey V. Davis, With a foreword by
  H.-J. Zimmermann.

\bibitem{Gal:86}
T.~G\'al.
\newblock Shadow prices and sensitivity analysis in linear programming under
  degeneracy, state-of-the-art-survey.
\newblock {\em OR Spektrum}, 8:59--71, 1986.

\bibitem{GaoYu2023FDEF}
Yu~Gao, Yang Liu, and Richard Peng.
\newblock Fully dynamic electrical flows: Sparse maxflow faster than
  goldberg–rao.
\newblock {\em SIAM journal on computing}, pages FOCS21--85--FOCS21--156, 2023.

\bibitem{MR0489903}
J.~Gauvin.
\newblock A necessary and sufficient regularity condition to have bounded
  multipliers in nonconvex programming.
\newblock {\em Math. Program.}, 12(1):136--138, 1977.

\bibitem{MR589261}
J.~Gauvin.
\newblock Shadow prices in nonconvex mathematical programming.
\newblock {\em Math. Program.}, 19(3):300--312, 1980.

\bibitem{MR1842881}
Jacques Gauvin.
\newblock Formulae for the sensitivity analysis of linear programming problems.
\newblock In {\em Approximation, optimization and mathematical economics
  ({P}ointe-\`a-{P}itre, 1999)}, pages 117--120. Physica, Heidelberg, 2001.

\bibitem{MR21:633}
A.J. Goldman and A.W. Tucker.
\newblock Theory of linear programming.
\newblock In {\em Linear inequalities and related systems}, pages 53--97.
  Princeton University Press, Princeton, N.J., 1956.
\newblock Annals of Mathematics Studies, no. 38.

\bibitem{ho_2000}
James~K. Ho.
\newblock Computing true shadow prices in linear programming.
\newblock {\em Informatica}, 11(4):421--434, 2000.

\bibitem{ImWolk:22}
Haesol Im and Henry Wolkowicz.
\newblock Revisiting degeneracy, strict feasibility, stability, in linear
  programming.
\newblock {\em European J. Oper. Res.}, 310(2):495--510, 2023.

\bibitem{JANSEN199715}
B.~Jansen, J.J. de~Jong, C.~Roos, and T.~Terlaky.
\newblock Sensitivity analysis in linear programming: just be careful!
\newblock {\em European Journal of Operational Research}, 101(1):15 -- 28,
  1997.

\bibitem{KaLoTeZi:83}
M.H. Karwan, V.~Lotfi, J.~Telgen, and S.~Zionts.
\newblock {\em Redundancy in mathematical programming}.
\newblock Springer-Verlag, New York, NY, 1983.

\bibitem{KnolmayerGerhard1982Anot}
Gerhard Knolmayer.
\newblock A note on the effects of degeneracy on cost coefficients ranges and
  an algorithm to resolve interpretation problems.
\newblock {\em IDEAS Working Paper Series from RePEc}, 1982.

\bibitem{MadryAleksander2013NCPw}
Aleksander Madry.
\newblock Navigating central path with electrical flows: From flows to
  matchings, and back.
\newblock In {\em 2013 IEEE 54th Annual Symposium on Foundations of Computer
  Science}, pages 253--262. IEEE, 2013.

\bibitem{MadryAleksander2016CMFw}
Aleksander Madry.
\newblock Computing maximum flow with augmenting electrical flows.
\newblock In {\em 2016 IEEE 57th Annual Symposium on Foundations of Computer
  Science (FOCS)}, pages 593--602. IEEE, 2016.

\bibitem{MARIANI20191178}
Francesca Mariani, Maria~Cristina Recchioni, and Mariateresa Ciommi.
\newblock Merton’s portfolio problem including market frictions: A
  closed-form formula supporting the shadow price approach.
\newblock {\em European Journal of Operational Research}, 275(3):1178--1189,
  2019.

\bibitem{murty1983linear}
K.G. Murty.
\newblock {\em Linear Programming}.
\newblock Wiley, 1983.

\bibitem{MR56:4815}
S.~M. Robinson.
\newblock A characterization of stability in linear programming.
\newblock {\em Operations Res.}, 25(3):435--447, 1977.

\bibitem{Rockafellar:70}
R.T. Rockafellar.
\newblock {\em Convex analysis}.
\newblock Princeton Landmarks in Mathematics. Princeton University Press,
  Princeton, NJ, 1997.
\newblock Reprint of the 1970 original, Princeton Paperbacks.

\bibitem{10.2307/2490273}
J.E. Strum.
\newblock Note on "two-sided shadow prices.
\newblock {\em Journal of Accounting Research}, 7(1):160--162, 1969.

\bibitem{Uzawa58_oppCost}
Hirofumi Uzawa.
\newblock A note on the menger-wieser theory of imputation.
\newblock {\em Zeitschrift für Nationalökonomie / Journal of Economics},
  18(3):318--334, 1958.

\bibitem{Vanderbei:98}
R.J. Vanderbei.
\newblock {\em Linear Programming: Foundations and Extensions}.
\newblock Kluwer Acad. Publ., Dordrecht, 1998.

\bibitem{WANG2022106038}
Zhaohua Wang, Yanwu Song, and Zhiyang Shen.
\newblock Global sustainability of carbon shadow pricing: The distance between
  observed and optimal abatement costs.
\newblock {\em Energy Economics}, 110:106038, 2022.

\bibitem{w10}
H.~Wolkowicz.
\newblock Shadow prices for an unstable convex program.
\newblock {\em Utilitas Math.}, 18:119--139, 1980.

\bibitem{w5}
H.~Wolkowicz.
\newblock Optimality conditions and shadow prices.
\newblock In {\em Mathematical programming with data perturbations, II
  (Washington, D.C., 1980)}, pages 49--63. Dekker, New York, 1983.

\end{thebibliography}


\addcontentsline{toc}{section}{\textbf{References}}




\phantomsection

\cleardoublepage

\appendix

\end{document}